\documentclass[preprint,12pt]{elsarticle}
\usepackage{amsmath,amssymb,amsthm}
\usepackage{lmodern}\usepackage[T1]{fontenc}\usepackage{microtype}
\usepackage{booktabs}
\usepackage{graphicx}
\usepackage{tikz}
\usepackage[dvipsnames]{xcolor}
\usepackage[hidelinks]{hyperref}
\usepackage{cleveref}

\newtheorem{theorem}{Theorem}
\newtheorem{proposition}[theorem]{Proposition}

\theoremstyle{remark}
\newtheorem{remark}[theorem]{Remark}
\newtheorem*{remarkfit}{Remark (interface-fitted grids)}
\newtheorem{corollary}[theorem]{Corollary}
\theoremstyle{definition}

\newcommand{\R}{\mathcal{R}}
\newcommand{\E}{\mathbb{E}}

\makeatletter
\def\ps@pprintTitle{%
  \let\@oddhead\@empty\let\@evenhead\@empty
  \let\@oddfoot\@empty\let\@evenfoot\@empty}
\makeatother

\begin{document}
\begin{frontmatter}

\title{Group-Dependent Meshes and Richardson Extrapolation\\ for Multigroup Neutron Diffusion}

\author[kth,df]{Carlos Jerez-Hanckes}
\ead{carlosjh@kth.se}
\address[kth]{Division of Numerical Analysis, Department of Mathematics,
KTH Royal Institute of Technology, Stockholm, Sweden}
\address[df]{Digital Futures, KTH Royal Institute of Technology, Stockholm, Sweden}

\begin{abstract}
In down-scattering multigroup diffusion, discretization errors in upstream groups enter the sources of
downstream groups. We bound their propagation on group-dependent finite element meshes in terms of
scattering-to-removal ratios. For linear outputs, an adjoint identity separates local Ritz contributions
from intergroup coupling. Under the stated regularity assumptions, the intergroup coupling contribution to the
output error after one Richardson step is $O(h^4)$ for lowest-order elements. In a shielding benchmark, grading only the thermal-group meshes reduces the
extrapolated detector error by nearly two orders of magnitude at equal degrees of freedom and improves the
extrapolated detector variance at comparable measured cost. We use the exact discrete adjoint to benchmark
second-moment computations. In the tests, the adjoint was fastest for full second-moment matrices. Sparse
tensor approximation was faster for fine-resolution variance maps with the smooth source covariances
tested, while the full-tensor approximation was more accurate for the exponential kernels tested.
\end{abstract}

\end{frontmatter}

\section{Introduction}\label{sec:intro}

The multigroup diffusion approximation~\cite{DuderstadtHamilton1976} discretizes the energy
variable of the neutron transport equation into $N_E$ groups and replaces transport by diffusion
within each group. Without upscattering and fission the resulting system is block lower
triangular: once the flux of the fastest group is known, the next group is a scalar
reaction--diffusion problem with a source that collects the scattering from all faster groups, and
so on down to the thermal range. Finite element codes exploit this structure by forward
substitution, and nothing prevents each group from using its own mesh, provided the scattering
sources are transferred consistently between meshes~\cite{WangRagusa2009,WangBangerthRagusa2009,WelchEtAl2017,OwensEtAl2017}.

Energy-dependent meshes for multigroup diffusion and transport are well established, including
adaptive refinement driven by a posteriori and goal-oriented (dual-weighted) estimators
\cite{WangRagusa2009,WangBangerthRagusa2009,WelchEtAl2017,OwensEtAl2017,TurcksinRagusaBangerth2010,WilsonEatonKophazi2024} and refinement on Cartesian meshes for mixed finite elements~\cite{CiarletDoMadiot2025}.
Wang and Ragusa~\cite{WangRagusa2009} and Wilson, Eaton and K\'oph\'azi~\cite{WilsonEatonKophazi2024}
refine each energy group on its own mesh with goal-oriented estimators; the present contribution is
complementary: an exact split of linear-output errors into local Ritz and coupling terms, a
scattering-to-removal bound on the coupling term, and the resulting sufficient condition, under the
stated regularity assumptions, for the coupling contribution to be $O(h^4)$ after one Richardson step.
Richardson extrapolation has been applied to finite-difference neutron diffusion
calculations~\cite{Makai1985,Lee1986}; there the truncation error drops to first order at boundaries
between material regions, so that with many regions or nonuniform meshes the assumed second-order error
expansion may not hold~\cite{Lee1986}.

In~\cite{FJM19} we computed the first and second moments of the flux under random sources with sparse
tensor finite elements and identified two obstacles: squared condition numbers in tensor product
formulations, and an accumulation of discretization error across energy groups~\cite[Thm.~5.7]{FJM19}.
The present paper makes four contributions.
\begin{enumerate}
\item \emph{A propagation bound.} Splitting each group's error into its local Ritz error and a propagated
part gives a finite triangular recurrence with scattering-to-removal coefficients for arbitrary
conforming group-dependent spaces (\cref{thm:split}), refining~\cite[Thm.~5.7]{FJM19}; in a smooth test
most of the group-to-group shift comes from the local errors (\cref{sec:homog}).
\item \emph{An exact split of output errors.} Within the standard adjoint
framework~\cite{BeckerRannacher2001}, the error of a linear output splits exactly into single-group terms
and a coupling term with a bound in terms of local primal and adjoint Ritz errors
(\cref{prop:functional}). Under the assumptions of
\cref{cor:rates} with $k=1$, the intergroup coupling contribution to the output error after one
Richardson step is $O(h^4)$.
\item \emph{Selective a priori grading.} Corner singularities of the thermal groups~\cite{Kellogg1975}
propagate to the groups they feed and break the extrapolation of detector responses. Grading only these
groups restores it, with an 85-fold error reduction relative to uniform meshes after one Richardson step
at equal degrees of freedom; the rule $\mu_e=\min(1,\lambda_e/2)$ chooses the exponents a priori, without a posteriori
estimators (\cref{sec:grading}).
\item \emph{Comparison of second-moment methods.} The discrete adjoint identity, exact for
finitely many linear outputs, serves as reference and timing baseline for sparse tensor
approximations~\cite{FJM19,vonPetersdorffSchwab2006,HarbrechtPetersSiebenmorgen2013} and multilevel Monte
Carlo~\cite{Giles2015,BarthSchwabZollinger2011}, for full $K\times K$ matrices and $K$-entry variance maps
(\cref{sec:moments,sec:comparison}).
\end{enumerate}

The paper is organized as follows. \Cref{sec:model} states the model, the discretization with
group-dependent tensor product meshes and the moment equations. \Cref{sec:analysis} contains the
error splitting and a homogeneous test. \Cref{sec:grading} treats corner singularities,
group-dependent grading and the mean and variance of a detector response. \Cref{sec:moments} describes the three methods for second moments, and
\cref{sec:comparison} compares them. \Cref{sec:conclusions} concludes.

\section{Model problem and discretization}\label{sec:model}

\subsection{Down-scattering multigroup diffusion}
Let $D\subset\mathbb{R}^2$ be a bounded polygon. For groups $e=1,\dots,N_E$ ordered by decreasing
energy, the fluxes $u^{(e)}$ satisfy
\begin{equation}\label{eq:strong}
\begin{aligned}
-\nabla\cdot\big(D^{(e)}\nabla u^{(e)}\big)+\sigma_r^{(e)}u^{(e)}
&=f^{(e)}+\sum_{\hat e<e}\sigma_s^{(\hat e\to e)}u^{(\hat e)}&&\text{in }D,\\
\tfrac12u^{(e)}+D^{(e)}\partial_n u^{(e)}&=0&&\text{on }\partial D,
\end{aligned}
\end{equation}
with piecewise constant diffusion coefficients $D^{(e)}>0$, equal to $D_r^{(e)}$ in the material region
$D_r$ ($r\in\{s,a,b\}$ in the examples below), removal cross sections
$\sigma_r^{(e)}>0$ and scattering cross sections $\sigma_s^{(\hat e\to e)}\ge0$, as
in~\cite{FJM19}. We impose the Marshak vacuum condition, as
in~\cite[Eq.~(5)]{FJM19}. In the $P_1$ approximation it sets the incoming partial current
$\tfrac14u^{(e)}+\tfrac12D^{(e)}\partial_nu^{(e)}$ to zero, with $n$ the outward unit
normal~\cite[\S3.1e, p.~134]{BellGlasstone1970}. The weak form reads: find $u^{(e)}\in H^1(D)$ such that
\begin{equation}\label{eq:weak}
a^{(e)}(u^{(e)},v)=\langle f^{(e)},v\rangle+\sum_{\hat e<e}\big(\sigma_s^{(\hat e\to e)}u^{(\hat e)},v\big)
\qquad\forall v\in H^1(D),
\end{equation}
where $(\cdot,\cdot)$ is the $L^2(D)$ inner product and
\[
a^{(e)}(u,v)=\int_D D^{(e)}\nabla u\cdot\nabla v+\int_D\sigma_r^{(e)}uv+\frac12\int_{\partial D}uv .
\]
Each $a^{(e)}$ is symmetric, continuous and coercive on $H^1(D)$, with constants
$c_2^{(e)}\ge c_1^{(e)}>0$, and also coercive in $L^2(D)$:
$a^{(e)}(v,v)\ge m_e\|v\|_{L^2}^2$ with $m_e\ge\min_D\sigma_r^{(e)}$. The system is solved by forward
substitution over $e$.

\subsection{Group-dependent finite element spaces}
On refinement level $l$, group $e$ is discretized in its own conforming space $V_{e,l}\subset H^1(D)$, and
the discrete solution lies in the multigroup space $\mathcal{V}_l=\prod_{e=1}^{N_E}V_{e,l+\delta_e}$, where
the level shifts $\delta_e$ are zero on the common-level hierarchy; the setting of~\cite{FJM19} is the
special case of one mesh for all groups. When the level is fixed we write $V_e$ for the space of group
$e$. Testing~\eqref{eq:weak} with functions supported in a single component
decouples the product-space Galerkin problem into one scalar problem per group:
\begin{equation}\label{eq:galerkin}
a^{(e)}(u_h^{(e)},v_h)=\langle f^{(e)},v_h\rangle+\sum_{\hat e<e}\big(\sigma_s^{(\hat e\to e)}u_h^{(\hat e)},v_h\big)
\qquad\forall v_h\in V_e .
\end{equation}
The only new ingredient compared with a common mesh is the evaluation of the $L^2$ pairings between
functions living on different meshes.

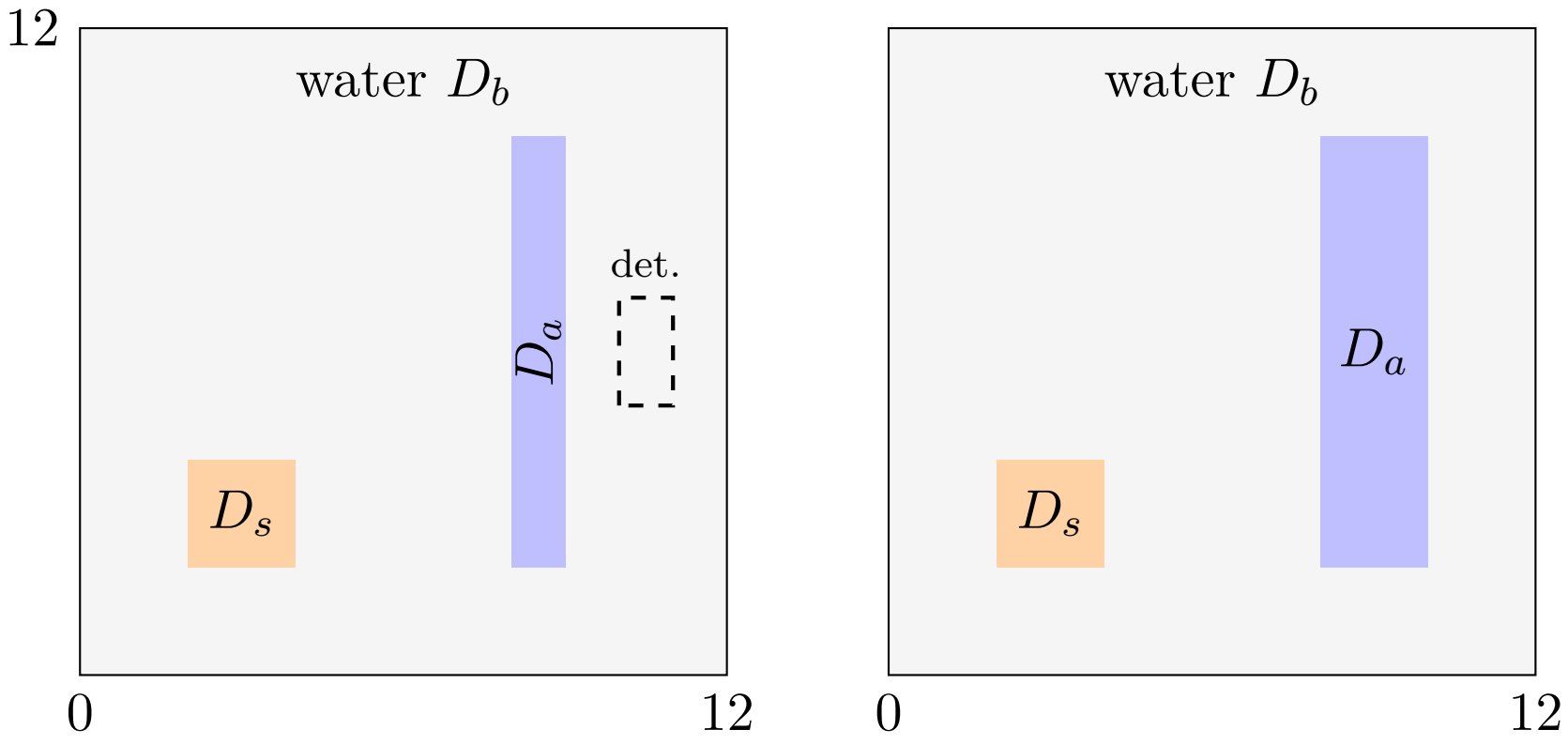
\begin{figure}[t]
\centering
\begin{tikzpicture}[scale=0.38]
\fill[gray!8] (0,0) rectangle (12,12);
\fill[orange!35] (2,2) rectangle (4,4); \node at (3,3) {\small $D_s$};
\fill[blue!25] (8,2) rectangle (9,10); \node[rotate=90] at (8.5,6) {\small $D_a$};
\draw[thick,dashed] (10,5) rectangle (11,7); \node[above] at (10.5,7) {\scriptsize det.};
\draw (0,0) rectangle (12,12);
\foreach \x in {0,12} \node[below] at (\x,0) {\small \x};
\node[left] at (0,12) {\small 12};
\node at (6,11) {\small water $D_b$};
\begin{scope}[xshift=15cm]
\fill[gray!8] (0,0) rectangle (12,12);
\fill[orange!35] (2,2) rectangle (4,4); \node at (3,3) {\small $D_s$};
\fill[blue!25] (8,2) rectangle (10,10); \node at (9,6) {\small $D_a$};
\draw (0,0) rectangle (12,12);
\foreach \x in {0,12} \node[below] at (\x,0) {\small \x};
\node at (6,11) {\small water $D_b$};
\end{scope}
\end{tikzpicture}
\caption{Configurations. Left: shielding problem of \cref{sec:grading}, with source
$D_s=[2,4]^2$, absorber $D_a=[8,9]\times[2,10]$ and detector $[10,11]\times[5,7]$ (dashed).
Right: configuration of \cref{sec:comparison}, with absorber $D_a=[8,10]\times[2,10]$, as
in~\cite[Fig.~4]{FJM19}. Cross sections from~\cite[Tables~1--2]{FJM19}.}
\label{fig:geometry}
\end{figure}

In this paper the domain is a rectangle and the inclusions are axis-parallel rectangles, with water as
their complement, so we use $\mathbb{Q}_1$ elements on tensor product grids
$\mathcal{G}_e=\mathcal{G}_e^x\times\mathcal{G}_e^y$, one per group (\cref{fig:geometry}). For $k\ge1$, the
$\mathbb{Q}_k$ space on a mesh of rectangles consists of the continuous functions whose restriction to each
rectangle lies in $\operatorname{span}\{x^iy^j:0\le i,j\le k\}$, i.e.\ has degree at most $k$ in each variable;
the $\mathbb{P}_k$ space on a triangulation, used in \cref{sec:homog,sec:grading}, consists of the continuous
functions whose restriction to each triangle has total degree at most $k$,
$\operatorname{span}\{x^iy^j:i+j\le k\}$~\cite{BrennerScott2008}. Both are conforming Lagrange spaces in
$H^1(D)$: $\mathbb{Q}_1$ (bilinear) and $\mathbb{P}_1$ (linear) have their nodes at the vertices, and the
higher-order spaces $\mathbb{Q}_2$ and $\mathbb{P}_2$ have additional nodes at the edge midpoints and, for
$\mathbb{Q}_2$, at the cell centers. All material
interfaces lie on axis-parallel grid lines of every grid. The
pairing in~\eqref{eq:galerkin} is then a sum of Kronecker products over the rectangles $r$ of a
coefficient-aligned partition of $D$, i.e.\ one on whose rectangles all coefficients are constant,
\begin{equation}\label{eq:crossmass}
\big(\sigma_s^{(\hat e\to e)}\varphi_i^{(\hat e)},\varphi_j^{(e)}\big)
=\sum_r\sigma_{s,r}^{(\hat e\to e)}\,\big(M_{x,r}^{e\hat e}\otimes M_{y,r}^{e\hat e}\big)_{ji},
\end{equation}
where $M_{x,r}^{e\hat e}$ is the one-dimensional mass matrix between the hat functions of
$\mathcal{G}_e^x$ and $\mathcal{G}_{\hat e}^x$ restricted to the $x$-extent of region $r$. It is
computed exactly by Gauss quadrature on the common refinement (supermesh) of the two
one-dimensional grids, and similarly in $y$. In general geometries the same role is played by the
supermesh constructions of~\cite{OwensEtAl2017}, or by nestedness of the group meshes.

Two families of grids are used. \emph{Uniform} grids refine every segment between consecutive
interface coordinates uniformly. \emph{Graded} grids with exponent $\mu\in(0,1]$ map a uniform
partition $t_i=i/m$ of each segment adjacent to a corner coordinate $c$ by
$t\mapsto|t|^{1/\mu}$ towards $c$ (symmetrically when both ends are corner coordinates). Both
families have the same number of cells per segment at a given level $l$, hence the same number of
unknowns.

\begin{remarkfit}
Aligning the material interfaces with grid lines is not used in \cref{thm:split} or
\cref{prop:functional} below, which require only conforming spaces and exactly evaluated pairings. It
serves two purposes. First, the coefficients are constant on every cell, so stiffness, mass and
cross-grid scattering matrices are assembled exactly and in the Kronecker form~\eqref{eq:crossmass}.
Second, for standard finite element spaces on unfitted meshes, an unresolved jump in the normal
derivative can reduce energy-norm convergence to order $h^{1/2}$~\cite{Babuska1970}. Extrapolation of
detector outputs on such meshes would require a separate analysis. Uniform and graded
grids are both interface-fitted here, so the comparisons in \cref{sec:grading,sec:comparison} are
between fitted meshes and do not favor one variant. The restriction to rectangular geometries is thus one
of the implementation. General geometries call for interface-fitted unstructured meshes for each group,
with the pairings evaluated as noted above and grading by local refinement towards the corners;
unfitted discretizations would need a separate analysis.
\end{remarkfit}

\paragraph{Data} Table~1 of~\cite{FJM19} lists removal cross sections $\sigma_r^{(e)}$ (so its caption; the
running text there calls them absorption cross sections), and Table~2 lists
$\sigma_s^{(e\to\hat e)}$ for $\hat e\ge e$ only, i.e.\ down-scattering; the diagonal in-group entries
cancel in the removal formulation and are not used. The row $(i,j)$ of~\cite[Table~2]{FJM19} gives
scattering from group $i+1$ to group $j+1$ in our numbering. We retain only entries with $j>i$.
The out-scattering
$\sum_{\hat e>e}\sigma_s^{(e\to\hat e)}$ never exceeds $\sigma_r^{(e)}$ by more than $0.3\%$,
consistent with the precision of the tabulated values. The configuration on the right of
\cref{fig:geometry} is that of~\cite[Fig.~4]{FJM19}, with $D_a=[8,10]\times[2,10]$ read off the
figure (the formula for $D_a$ in the text there is misprinted); the configuration on the left narrows
the absorber to $[8,9]\times[2,10]$ to place a detector behind it.

\subsection{Random sources and second moments}
Write $\mathbf{u}=(u^{(e)})_{e=1}^{N_E}$ and $\mathbf{f}=(f^{(e)})_{e=1}^{N_E}$, and let $\mathcal{S}$ denote the
(deterministic, linear) solution operator of~\eqref{eq:weak}, $\mathbf{u}=\mathcal{S}\mathbf{f}$. For random
sources with known first and second moments we write, following~\cite{FJM19},
$\mathcal{F}=\E[\mathbf{f}\otimes\mathbf{f}]$ and $\mathcal{U}=\E[\mathbf{u}\otimes\mathbf{u}]$ for the raw
second moments, and $\mathcal{C}_f=\E[(\mathbf{f}-\E[\mathbf{f}])\otimes(\mathbf{f}-\E[\mathbf{f}])]$ for the
centered source covariance. Then $\E[\mathbf{u}]=\mathcal{S}\E[\mathbf{f}]$ and
$\mathcal{U}=(\mathcal{S}\otimes\mathcal{S})\mathcal{F}$ solves a deterministic problem on
$D\times D$~\cite{FJM19,vonPetersdorffSchwab2006}. In the examples the source has a fixed spectrum,
$f^{(e)}=s_e\,g$, with a scalar random field $g$, so that $\E[\mathbf{f}]$ and $\mathcal{F}$ are determined
by the mean and the second moment of $g$. For outputs we take scalar spatial weights $q_k$ and group
weights $w_e$, set $\mathbf{q}_k=(w_eq_k)_{e=1}^{N_E}$, and define
$Q_k(\mathbf{u})=(\mathbf{q}_k,\mathbf{u})=\sum_e(w_eq_k,u^{(e)})$, the inner product in $L^2(D)^{N_E}$, and
$\mathbf{Q}=(Q_k(\mathbf{u}))_{k=1}^K$. We compute either the raw second-moment matrix
$\E[\mathbf{Q}\mathbf{Q}^\top]$ (\cref{sec:comparison}) or the centered variances $\operatorname{Var}Q_k$,
the diagonal entries of the output covariance $\E[(\mathbf{Q}-\E\mathbf{Q})(\mathbf{Q}-\E\mathbf{Q})^\top]$
(\cref{sec:meanvar,sec:meshscale}).

\section{Error propagation across groups}\label{sec:analysis}

\subsection{An error splitting}
Let $\R_e:H^1(D)\to V_e$ be the Ritz projection of $a^{(e)}$ and
$\varepsilon_e:=u^{(e)}-u_h^{(e)}$. Subtracting~\eqref{eq:galerkin} from~\eqref{eq:weak} gives
\begin{equation}\label{eq:split}
\begin{gathered}
\varepsilon_e=\underbrace{u^{(e)}-\R_eu^{(e)}}_{\text{local Ritz error}}+\theta_e,\\
\theta_e\in V_e:\quad
a^{(e)}(\theta_e,v_h)=\sum_{\hat e<e}\big(\sigma_s^{(\hat e\to e)}\varepsilon_{\hat e},v_h\big)
\quad\forall v_h\in V_e .
\end{gathered}
\end{equation}
The local term is the error of the group solved with exact upstream fluxes; the propagated term
$\theta_e$ is the discrete response to the upstream errors, which enter only through $L^2$ pairings.

\begin{theorem}\label{thm:split}
Let each $V_e\subset H^1(D)$ be conforming, possibly different for every group, and let the scattering
pairings in~\eqref{eq:galerkin} be evaluated exactly. Write $\gamma_{e\hat e}:=\|\sigma_s^{(\hat e\to e)}\|_{L^\infty}$,
$\eta_e:=\|u^{(e)}-\R_eu^{(e)}\|_{L^2}$, $E_e:=\|\varepsilon_e\|_{L^2}$, and let $G$ be the strictly lower
triangular matrix with entries $G_{e\hat e}=\gamma_{e\hat e}/m_e$ for $\hat e<e$. Then
\begin{align}
\|\theta_e\|_{L^2}&\le\frac1{m_e}\sum_{\hat e<e}\gamma_{e\hat e}\|\varepsilon_{\hat e}\|_{L^2},
\label{eq:thetaL2}\\
\|\theta_e\|_{H^1}&\le\frac1{c_1^{(e)}}\sum_{\hat e<e}\gamma_{e\hat e}\|\varepsilon_{\hat e}\|_{L^2},
\label{eq:thetaH1}
\end{align}
and, componentwise,
\begin{equation}\label{eq:recurrence}
E\le\eta+GE,\qquad\text{hence}\qquad E\le(I-G)^{-1}\eta=\sum_{k=0}^{N_E-1}G^k\eta .
\end{equation}
\end{theorem}

\begin{proof}
Testing~\eqref{eq:split} with $v_h=\theta_e$ and using $a^{(e)}(v,v)\ge m_e\|v\|_{L^2}^2$,
\[
m_e\|\theta_e\|_{L^2}^2\le a^{(e)}(\theta_e,\theta_e)=\sum_{\hat e<e}\big(\sigma_s^{(\hat e\to e)}\varepsilon_{\hat e},\theta_e\big)
\le\sum_{\hat e<e}\gamma_{e\hat e}\|\varepsilon_{\hat e}\|_{L^2}\|\theta_e\|_{L^2},
\]
which is~\eqref{eq:thetaL2}; with $a^{(e)}(v,v)\ge c_1^{(e)}\|v\|_{H^1}^2$ and
$\|\theta_e\|_{L^2}\le\|\theta_e\|_{H^1}$ the same computation gives~\eqref{eq:thetaH1}. The triangle
inequality in~\eqref{eq:split} and~\eqref{eq:thetaL2} give $E_e\le\eta_e+\sum_{\hat e<e}G_{e\hat e}E_{\hat e}$.
Since $G$ is nonnegative and strictly lower triangular, $G^{N_E}=0$, and forward substitution yields
\eqref{eq:recurrence} with the finite Neumann series, whose terms are nonnegative.
\end{proof}

The bounds use neither regularity nor quasi-uniformity, only conformity and exact pairings, so they
apply verbatim to the group-dependent graded grids of \cref{sec:grading}. Rates follow once the local
errors are known.

\begin{corollary}\label{cor:rates}
If $\eta_e=O(h^{k+1})$ and $\|u^{(e)}-\R_eu^{(e)}\|_{H^1}=O(h^k)$ for all $e$, as for $\mathbb{P}_k$ or
$\mathbb{Q}_k$ elements on quasi-uniform meshes when $u^{(e)}\in H^{k+1}(D)$ and the problems
$a^{(e)}(w,v)=(g,v)$ are $H^2$-regular (Aubin--Nitsche), then
\[
E_e=O(h^{k+1}),\qquad\|\theta_e\|_{L^2}=O(h^{k+1}),\qquad\|\theta_e\|_{H^1}=O(h^{k+1})
\]
for every $e$. These are upper bounds: the propagated error is bounded at the order of the local error in
$L^2$ and one order above the local error in $H^1$; particular propagated errors may be smaller.
\end{corollary}

\begin{remark}
\Cref{thm:split} refines rather than contradicts~\cite[Thm.~5.7 and Remark~5.8]{FJM19}: that
bound estimates the upstream errors in the norm of the target error and accumulates products of
continuity-to-coercivity ratios, whereas~\eqref{eq:recurrence} uses only $L^2$ norms and the ratios
$\gamma_{e\hat e}/m_e$. The common $L^2$ convergence order in~\cite[Fig.~1]{FJM19} is consistent with
\cref{cor:rates}. \Cref{sec:homog} separates the local and propagated contributions to the
differences between groups.
\end{remark}

\subsection{A homogeneous test}\label{sec:homog}
To separate the two terms in~\eqref{eq:split}, each group is also solved with the exact upstream
flux, which gives $\R_eu^{(e)}$ and hence the local Ritz error. We use $\mathbb{P}_1$ on three nested levels of a uniform
triangulation of $[0,12]^2$, the water data of~\cite{FJM19} for all 20 groups and the manufactured
solution~\cite[Eq.~(72)]{FJM19}. \Cref{tab:homog} reports, on the finest level ($129\times129$
nodes), the ratio of the total error of forward substitution to the local Ritz error.

\begin{table}[t]
\centering
\caption{Homogeneous problem, $\mathbb{P}_1$, $16\,641$ unknowns per group. Relative local Ritz
error $\eta_e/\|u^{(e)}\|_{L^2}$, and ratios to $\eta_e$ of the total error $E_e$ and of the
bound~\eqref{eq:recurrence}, which is applied to the absolute errors $\eta_e$ before normalizing.}
\label{tab:homog}
\begin{tabular}{rcccc}
\toprule
group & $\eta_e/\|u^{(e)}\|$ & total/local, $L^2$ & bound~\eqref{eq:recurrence}/local & total/local, $H^1$\\
\midrule
1  & $2.4\times10^{-5}$ & 1.000 & 1.00 & 1.000\\
4  & $2.6\times10^{-5}$ & 1.109 & 1.53 & 1.000\\
12 & $3.2\times10^{-5}$ & 1.285 & 3.77 & 1.000\\
15 & $3.1\times10^{-5}$ & 1.517 & 6.77 & 1.000\\
16 & -- & 2.689 & 16.5 & --\\
17 & -- & 2.189 & 13.8 & --\\
18 & $3.6\times10^{-5}$ & 1.093 & 3.06 & 1.000\\
19 & $8.0\times10^{-5}$ & 1.003 & 1.05 & 1.000\\
\bottomrule
\end{tabular}
\end{table}

The $H^1$ ratios are $1.000$--$1.002$ in every group and on every level, as~\eqref{eq:thetaH1} and
\cref{cor:rates} predict. The $L^2$ ratios are independent of $h$, at most $2.7$ (group~16), and below the
recurrence bound~\eqref{eq:recurrence} in every group. The bound overestimates the total error by a
factor between $1$ and $6.3$, the largest in groups 16--17: along the slowing-down chain the rows of $G$
sum to almost one, and the bound compounds them. The local error itself grows from
$2.4\times10^{-5}$ in group~1 to $8.0\times10^{-5}$ in group~19, a factor of $3.3$: most of the
group-to-group shift is due to the local constants, not to propagation. Feeding the sweep with
Richardson-extrapolated upstream fluxes, read as $\mathbb{P}_2$ functions on the coarser level,
reduces the propagated error (the excess in group~15 decreases as $10\%\to2\%\to0.5\%\to0.1\%$), but
costs three solves per group and was not competitive with one additional uniform refinement; we do
not pursue it further.

\subsection{Functional errors and Richardson extrapolation}\label{sec:functional}
The bounds of \cref{thm:split} cannot justify extrapolation, which needs an expansion of the error. For a
linear output $Q(\mathbf{u})=(\mathbf{q},\mathbf{u})$, $\mathbf{q}=(q_e)_{e=1}^{N_E}\in L^2(D)^{N_E}$, let
$\boldsymbol{\zeta}=\mathcal{S}^*\mathbf{q}$ be the adjoint flux, obtained by backward substitution from
$a^{(e)}(\zeta^{(e)},v)=(q_e,v)+\sum_{\tilde e>e}(\sigma_s^{(e\to\tilde e)}\zeta^{(\tilde e)},v)$ for all
$v\in H^1(D)$, let $\boldsymbol{\zeta}_h$ be its Galerkin approximation in the spaces $V_e$, and write
$\delta u_e:=u^{(e)}-\R_eu^{(e)}$, $\delta\zeta_e:=\zeta^{(e)}-\R_e\zeta^{(e)}$ and $\eta^*_e:=\|\delta\zeta_e\|_{L^2}$.
The following identity uses the standard adjoint and Galerkin-orthogonality
framework~\cite{BeckerRannacher2001} to separate the local Ritz terms from intergroup coupling; the
explicit decomposition into $L_h$ and $P_h$ and the scattering-to-removal bound on $P_h$ are specific to
the multigroup setting.

\begin{proposition}\label{prop:functional}
Under the assumptions of \cref{thm:split}, $Q(\mathbf{u})-Q(\mathbf{u}_h)=L_h+P_h$ with
\begin{equation}\label{eq:funcid}
L_h=\sum_e a^{(e)}(\delta u_e,\delta\zeta_e),\qquad
P_h=\sum_e\sum_{\tilde e>e}\big(\sigma_s^{(e\to\tilde e)}(\zeta_h^{(\tilde e)}-\zeta^{(\tilde e)}),\delta u_e\big),
\end{equation}
and
\begin{equation}\label{eq:Pbound}
|P_h|\le\sum_e m_e\,\eta^*_e\,\beta_e,\qquad \beta:=G(I-G)^{-1}\eta .
\end{equation}
\end{proposition}

\begin{proof}
Testing the equation for $\theta_e$ in~\eqref{eq:split} with
$\zeta_h^{(e)}$ and the discrete adjoint equation with $\theta_e$, and summing over $e$, we find that the terms
$(\sigma_s^{(e\to\tilde e)}\zeta_h^{(\tilde e)},\theta_e)$ cancel and that
$\sum_e(q_e,\theta_e)=\sum_e\sum_{\tilde e>e}(\sigma_s^{(e\to\tilde e)}\zeta_h^{(\tilde e)},\delta u_e)$ remains.
Adding $\sum_e(q_e,\delta u_e)$ and using $(q_e,\delta u_e)+\sum_{\tilde e>e}(\sigma_s^{(e\to\tilde e)}\zeta^{(\tilde e)},\delta u_e)
=a^{(e)}(\zeta^{(e)},\delta u_e)=a^{(e)}(\delta\zeta_e,\delta u_e)$ (Galerkin orthogonality of
$\R_e$) gives~\eqref{eq:funcid}. The adjoint system has the structure of~\eqref{eq:weak} with the group
order reversed, so \cref{thm:split} gives $Z\le(I-G^*)^{-1}\eta^*$ for
$Z_e:=\|\zeta^{(e)}-\zeta_h^{(e)}\|_{L^2}$, with $G^*=D_m^{-1}G^\top D_m$ and $D_m=\operatorname{diag}(m_e)$.
Hence $|P_h|\le\eta^\top G^\top D_mZ\le\eta^\top G^\top(I-G^\top)^{-1}D_m\eta^*$, which
is~\eqref{eq:Pbound}.
\end{proof}

By~\eqref{eq:thetaL2} and~\eqref{eq:recurrence}, $\beta_e$ bounds the propagated error
$\|\theta_e\|_{L^2}$: the coupling term is bounded by local adjoint errors times bounds for the
propagated primal errors, while $L_h$ involves each group separately. The coupling term is $O(h^4)$
whenever the right-hand side of~\eqref{eq:Pbound} is; a sufficient condition is $\eta_e=O(h^2)$ and
$\eta^*_e=O(h^2)$ for all $e$, which holds under the assumptions of \cref{cor:rates} with $k=1$, applied
to $\mathbf{u}$ and $\boldsymbol{\zeta}$. If $|P_h|\le C_Ph^4$ and each local term admits an expansion $a^{(e)}(\delta u_e,\delta\zeta_e)=c_eh^2+r_{e,h}$ with $c_e$ independent
of $h$ and $|r_{e,h}|\le K_eh^{2+\nu_e}$, $\nu_e\in(0,2]$, then the extrapolated value
$\tilde Q_h=\frac13\big(4Q(\mathbf{u}_{h/2})-Q(\mathbf{u}_h)\big)$, with all groups refined once, satisfies
\begin{equation}\label{eq:richbound}
|Q(\mathbf{u})-\tilde Q_h|\le\sum_e\frac{1+2^{-\nu_e}}{3}\,K_e\,h^{2+\nu_e}+\frac{5}{12}\,C_Ph^4 .
\end{equation}
Under these two assumptions, group-to-group coupling does not limit the gain of extrapolation. For
smooth solutions on certain uniform meshes, expansions of the local terms are single-group results of
Blum--Lin--Rannacher type~\cite{BlumLinRannacher1986}; for reentrant boundary corners, expansions in
fractional powers of $h$ and their use in extrapolation are analyzed in~\cite{BlumRannacher1987}. The
uniform-mesh results in \cref{sec:grading} are consistent with noninteger powers of $h$ at
material-interface corners. On the graded
meshes of \cref{sec:grading}, \cref{cor:rates} does not apply as stated, and we prove neither the
expansion nor the $O(h^4)$ bound on the coupling term there. In a one-dimensional check with four groups on group-dependent meshes
(Supplementary Material, Section~S2), \eqref{eq:funcid} held to the accuracy of the linear solver,
$|P_h|$ decreased by a factor of 16 per refinement, and~\eqref{eq:Pbound} overestimated it by a factor
of 40--46.

\section{Corner singularities and group-dependent grading}\label{sec:grading}

\subsection{The shielding problem}
We now take the configuration on the left of \cref{fig:geometry}: a Pu source region $D_s$, a
lead absorber $D_a$ and water elsewhere, all 20 groups with the region-wise data
of~\cite[Tables~1--2]{FJM19}, and a source with spectrum $s=(1,0.8,0.5,0.2)$ in groups 1--4. The
output is the detector response $Q=\int_{[10,11]\times[5,7]}\sum_ew_eu^{(e)}$, either for all groups
($w_e=1$, total flux) or for groups 18--20.

\subsection{Diagnosis}
On uniformly refined meshes (here $\mathbb{P}_1$ on a $12\times12$ coarse mesh with randomly
perturbed interior nodes and five red refinements, up to $148\,225$ unknowns per group), groups
1--18 converge at the expected rate. We use the signed increment ratio
$r_l=(J_{l-1}-J_{l-2})/(J_l-J_{l-1})$ of a sequence $J_l$ of computed responses, which tends to $2^p$ for
convergence of order $p$ in $h$ and is negative when successive increments change sign. For groups 1--18
$r_l=3.8$--$4.0$. For groups 19 and 20, the increment ratios range from 1.83 to 2.41, an observed order of
$0.9$--$1.3$ (\cref{tab:diag}). Unperturbed meshes give the same rates.

Two features point to the cause. First, group~20 closely mirrors group~19. It is fed almost entirely
by down-scattering from group~19, so it receives that group's error, but it also has a strong corner
singularity of its own ($\lambda=0.68$ at the source region, \cref{tab:lambda}); its slow rate
therefore cannot be attributed to inheritance alone, and \cref{sec:meanvar} separates the two
contributions. Second, the slow rate disappears when the material contrast is removed for these two
groups. Replacing the source material by water for groups 19--20
leaves the rate slow, and so does replacing the absorber; replacing both restores second order. In
group~19 the diffusion coefficient jumps by a factor of about 14 at the absorber and about 20 at the
source region. Such jumps at the corners of rectangular inclusions produce singular functions
$r^\lambda\phi(\vartheta)$ with $\lambda<1$~\cite{Kellogg1975}, and the observed order is consistent
with $\lambda\approx0.6$.

\begin{table}[t]
\centering
\caption{Ratios of successive increments of the detector response on uniformly refined meshes
(4 means $O(h^2)$). Last block: diagnostics in which groups 19--20 see water instead of the indicated
material.}
\label{tab:diag}
\begin{tabular}{ll}
\toprule
groups / variant & increment ratios, levels 1--5\\
\midrule
1--4 & 3.80, 3.91, 3.96, 3.98\\
18 & 3.76, 3.94, 4.00, 4.02\\
19 & 1.83, 1.96, 2.24, 2.41\\
20 & 1.88, 1.86, 2.22, 2.40\\
total flux & 4.98, 9.61, $-3.19$, 1.08\\
\midrule
group 19, source region replaced & 1.68, 1.77, 2.13, 2.36\\
group 19, absorber replaced & 6.33, 2.12, 2.02, 2.26\\
group 19, both replaced & $-7.17$, 2.45, 4.22, 5.06\\
\bottomrule
\end{tabular}
\end{table}

The thermal groups carry $0.706$ of the total-flux response $1.208$. Mixing an $O(h^2)$ part with an
$O(h^{1.3})$ part makes the convergence of the total erratic (last row of the first block), so that
extrapolating the total fails. This is the practically important consequence.

\subsection{Grading the thermal groups only}
We repeat the computation with $\mathbb{Q}_1$ on tensor product grids, one per group, coupled through
\eqref{eq:crossmass}. The grids of groups 19--20 are graded towards the corner coordinates with
exponent $\mu$; all others are uniform unless stated. All variants have the same number of unknowns
per group, and comparisons below are at equal numbers of unknowns; wall-clock comparisons are made
only where times were measured. The reference value is a double Richardson (Romberg)
extrapolation of a seven-level graded computation ($591\,361$ unknowns per group), whose last two
values agree to $7.5\times10^{-10}$.

\begin{figure}[t]
\centering
\includegraphics[width=\linewidth]{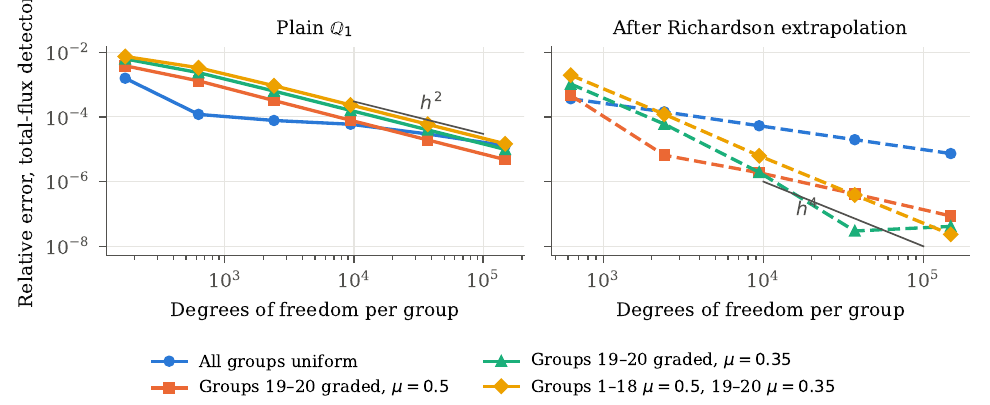}
\caption{Relative error of the total-flux detector response against the number of unknowns per
group, for uniform and group-dependent graded meshes. Left: plain $\mathbb{Q}_1$. Right: after one
Richardson step. All configurations at a given abscissa have the same number of unknowns.}
\label{fig:grading}
\end{figure}

\begin{table}[t]
\centering
\caption{Relative error of the total-flux detector response at $148\,225$ unknowns per group.}
\label{tab:graderr}
\small
\begin{tabular}{lcc}
\toprule
configuration & plain $\mathbb{Q}_1$ & after Richardson\\
\midrule
all groups uniform & $1.3\times10^{-5}$ & $7.4\times10^{-6}$\\
groups 19--20 graded, $\mu=0.5$ & $4.8\times10^{-6}$ & $8.7\times10^{-8}$\\
groups 19--20 graded, $\mu=0.35$ & $9.9\times10^{-6}$ & $4.1\times10^{-8}$\\
all groups graded, $\mu=0.5$ & $9.6\times10^{-6}$ & $2.2\times10^{-8}$\\
groups 1--18 $\mu=0.5$, groups 19--20 $\mu=0.35$ & $1.5\times10^{-5}$ & $2.3\times10^{-8}$\\
\bottomrule
\end{tabular}
\end{table}

\Cref{fig:grading} and \cref{tab:graderr} show the outcome.
\begin{itemize}
\item Without grading, extrapolation merely halves the error, since groups 19--20 are not in the
$h^2$ regime. For finite-difference diffusion codes, Lee~\cite{Lee1986} cautioned that the first-order
truncation error at region boundaries can invalidate $h^2$ extrapolation; in the finite element setting
here, the limitation comes from the corner singularities of groups 19--20.
\item Grading groups 19--20 with $\mu=0.5$ restores the observed second-order rate there (increment
ratios $4.22,4.27,4.26$). After one Richardson step at $148\,225$ unknowns per group the error is
$8.7\times10^{-8}$, against $7.4\times10^{-6}$ with all groups on uniform meshes after the same step
(first row of \cref{tab:graderr}), a factor of about 85; on the graded meshes alone the Richardson step gains a factor of about 55 ($4.8\times10^{-6}\to
8.7\times10^{-8}$). For the groups 18--20 detector the
error drops from $1.3\times10^{-5}$ to $1.5\times10^{-7}$.
\item On the hierarchy with $\mu=0.5$ for groups 1--18 and $\mu=0.35$ for groups 19--20 (last row of
\cref{tab:graderr}), the finest extrapolated increment ratios were 15.9 for the groups 1--18 response, 16.5
for group 19, and 21 for group 20; a ratio near 16 is consistent with fourth-order behavior over these
refinements. With only groups 19--20 graded, the ratios for the groups 1--18 response remained between 9
and 14, the corners being weakly singular there as well. The 85-fold comparison above uses $\mu=0.5$ for
groups 19--20 only, which satisfies the energy-norm condition $\mu<\lambda$~\cite{BabuskaKelloggPitkaranta1979}
but not $\mu\le\lambda/2$ (\cref{sec:automu}).
\item Grading all groups with $\mu=0.5$ gives $2.2\times10^{-8}$ after one Richardson step, about four
times lower than grading groups 19--20 only. Levels 4 and 5, which one Richardson step at $148\,225$
unknowns per group needs, took 40--42\,s with all groups uniform, 41--42\,s with groups 19--20 graded and
39--42\,s with all groups graded (grid set-up, assembly and the 20 group solves; two runs each). Grading
only groups 19--20 thus has no timing advantage here; it recovers much of the benefit of grading and
extrapolation in this benchmark. Savings from assigning finer levels to selected groups are reported in
\cref{sec:meshscale}.
\item Without extrapolation, grading changes the error little at the same number of unknowns. Its
benefit is that the observed convergence becomes regular enough for extrapolation.
\end{itemize}

\subsection{Choosing the grading exponents a priori}\label{sec:automu}
At a corner where a material with diffusion coefficient $k_1$ occupies a sector of angle $\alpha$ and
a material with coefficient $k_2$ the rest, the leading singular function is
$r^\lambda\Phi(\vartheta)$, where $\Phi$ is piecewise of the form $A\cos\lambda\vartheta+B\sin\lambda\vartheta$
and satisfies continuity of $\Phi$ and of $k\Phi'$ across both rays~\cite{Kellogg1975}. This gives a
$4\times4$ determinant condition whose smallest root in $(0,1]$ we compute numerically for every group
and every corner ($\alpha=\pi/2$, $k_1/k_2=D_r^{(e)}/D_b^{(e)}$). Graded meshes recover quasi-optimal
finite element rates for transmission problems with coefficient jumps at such
corners~\cite{LiMazzucatoNistor2010}; the extrapolation behavior on the graded meshes used here is
observed rather than proved. As a heuristic, the singular part of
the energy error behaves like $h^{\lambda/\mu}$ on grids graded with exponent $\mu$ (uniform grids:
$\mu=1$), and that of a functional error, by duality with an equally singular adjoint, like
$h^{2\lambda/\mu}$. A target observed order $p$ for a functional then asks for $\mu\le2\lambda/p$:
$p=2$ gives the energy condition $\mu<\lambda$ of~\cite{BabuskaKelloggPitkaranta1979}, $p=4$
(linear elements plus one Richardson step, or plain quadratic elements) gives $\mu\le\lambda/2$, and
$p=6$ (quadratic elements plus one step) gives $\mu\le\lambda/3$. We use the corner-informed rule
\begin{equation}\label{eq:mu}
\mu_e=\min\big(1,\tfrac12\lambda_e\big),\qquad \lambda_e=\min_{\text{corners}}\lambda .
\end{equation}
It sits at the threshold $\mu=\lambda/2$, where a logarithmic factor may appear. Equation~\eqref{eq:mu}
assigns an exponent to every group; the decision in \cref{sec:grading} to grade only groups 19--20 came
from the diagnosis of the benchmark. \Cref{prop:functional}
separates the local functional errors from the coupling term. A sufficient condition for fourth-order
convergence after one Richardson step is $L_h=ch^2+O(h^4)$ and $P_h=O(h^4)$.
The graded-mesh experiments provide numerical evidence of this behavior. For the total-flux detector with groups 19--20 graded ($\mu=0.5$), the
terms of~\eqref{eq:funcid} evaluated against fine-space references (Supplementary Material, Section~S3)
show that $L_h$ carries the error and that the coupling contribution after one Richardson step,
$(4P_{h/2}-P_h)/3$, is about 200 times smaller than the extrapolated error in \cref{tab:graderr}.

\begin{table}[t]
\centering
\caption{Corner singular exponents for the configuration of \cref{sec:grading} (selected groups),
from the contrast of each group's diffusion coefficient to that of water, and the grading
exponent~\eqref{eq:mu}.}
\label{tab:lambda}
\begin{tabular}{rccccc}
\toprule
group & $D_s^{(e)}/D_b^{(e)}$ & $D_a^{(e)}/D_b^{(e)}$ & $\lambda$ (source) & $\lambda$ (absorber) & $\mu_e$\\
\midrule
1  & 0.94 & 2.12 & 0.990 & 0.885 & 0.44\\
4  & 1.02 & 1.08 & 0.997 & 0.988 & 0.49\\
16 & 0.55 & 0.38 & 0.907 & 0.857 & 0.43\\
18 & 1.20 & 0.84 & 0.971 & 0.971 & 0.49\\
19 & 20.42 & 14.39 & 0.700 & 0.713 & 0.35\\
20 & 68.87 & 6.46 & 0.677 & 0.762 & 0.34\\
\bottomrule
\end{tabular}
\end{table}

\Cref{tab:lambda} shows that the rule singles out groups 19--20 ($\lambda\approx0.68$--$0.70$) and
assigns $\mu_e=0.43$--$0.49$ to all others, essentially the hand-picked configuration of
\cref{tab:graderr}. The exponent $\lambda=0.70$ also predicts the observed uniform-mesh order $2\lambda\approx1.4$
of group 19. With the automatic exponents, the error of the total-flux response at $148\,225$
unknowns per group is $1.6\times10^{-5}$ plain and $2.7\times10^{-8}$ after extrapolation, against
$2.3\times10^{-8}$ for the hand-picked exponents and $7.4\times10^{-6}$ on uniform meshes.

\subsection{Comparison with quadratic elements}\label{sec:q2}
To assess the effect of polynomial degree, we repeat the detector calculation with $\mathbb{Q}_2$
elements on the same tensor grids, with cross-grid scattering again assembled exactly on the 1D supermesh (three-point Gauss rule),
and compare at equal numbers of unknowns: $\mathbb{Q}_2$ on level $l-1$ has as many unknowns per group as
$\mathbb{Q}_1$ on level $l$. For $\mathbb{Q}_p$ the singular part of the functional error behaves like
$h^{2\lambda/\mu}$ on graded meshes, so by the heuristic of \cref{sec:automu} the rule~\eqref{eq:mu} targets
plain $O(h^4)$ convergence and $\mu_e=\min(1,\lambda_e/3)$ targets $O(h^6)$ after one Richardson step. \Cref{tab:q2} shows the outcome.

\begin{table}[t]
\centering
\caption{Total-flux detector response, relative error at equal unknowns per group, plain and after one
Richardson step (factor 4 for $\mathbb{Q}_1$, 16 for $\mathbb{Q}_2$). Time: the two finest levels of one
run, as needed for extrapolation (finest $\mathbb{Q}_2$ level alone: 54\,s). Graded meshes use the
automatic exponents.}
\label{tab:q2}
\resizebox{\linewidth}{!}{%
\begin{tabular}{lccccc}
\toprule
& \multicolumn{2}{c}{plain} & \multicolumn{2}{c}{extrapolated} & \\
\cmidrule(lr){2-3}\cmidrule(lr){4-5}
discretization & $37\,249$ & $148\,225$ & $37\,249$ & $148\,225$ & time\\
\midrule
$\mathbb{Q}_1$, uniform & $3.0\times10^{-5}$ & $1.3\times10^{-5}$ & $2.0\times10^{-5}$ & $7.4\times10^{-6}$ & \\
$\mathbb{Q}_2$, uniform & $2.0\times10^{-5}$ & $7.3\times10^{-6}$ & $1.7\times10^{-5}$ & $6.5\times10^{-6}$ & \\
$\mathbb{Q}_1$, graded, $\mu_e=\lambda_e/2$ & $6.4\times10^{-5}$ & $1.6\times10^{-5}$ & $4.5\times10^{-7}$ & $2.7\times10^{-8}$ & 34\,s\\
$\mathbb{Q}_2$, graded, $\mu_e=\lambda_e/2$ & $5.9\times10^{-7}$ & $4.7\times10^{-8}$ & $1.9\times10^{-7}$ & $1.1\times10^{-8}$ & 62\,s\\
$\mathbb{Q}_2$, graded, $\mu_e=\lambda_e/3$ & $1.2\times10^{-6}$ & $8.1\times10^{-8}$ & $2.2\times10^{-7}$ & $5.9\times10^{-9}$ & 62\,s\\
\bottomrule
\end{tabular}}
\end{table}

\begin{itemize}
\item \emph{On uniform meshes $\mathbb{Q}_2$ gains nothing in rate.} Both element degrees converge like
$h^{1.4}$ (increment ratios 2.5--2.8 for the groups 18--20 response; the total response of $\mathbb{Q}_1$
is erratic owing to cancellation), the rate $h^{2\lambda}$ set by the thermal corners, and
extrapolation barely helps. The corner singularity, not the element degree, limits accuracy.
\item \emph{On graded meshes plain $\mathbb{Q}_2$ is about as accurate as $\mathbb{Q}_1$ with
extrapolation, at higher cost.} The plain graded $\mathbb{Q}_2$ error ($4.7\times10^{-8}$, finest level
alone 54\,s) is within a factor of two of graded $\mathbb{Q}_1$ after one Richardson step ($2.7\times10^{-8}$,
both levels 34\,s); a $\mathbb{Q}_2$ sweep costs 1.9 times a $\mathbb{Q}_1$ sweep at the same number of
unknowns (LU fill $3.3\times10^7$ against $2.3\times10^7$ nonzeros per group). Graded $\mathbb{Q}_2$ with
extrapolation is the most accurate option ($5.9\times10^{-9}$, close to the $\sim10^{-9}$ accuracy of the
reference), but the increment ratios of the plain $\mathbb{Q}_2$ sequence (11--13, where fourth order gives
16) show that it is not yet in the asymptotic regime at these resolutions.
\end{itemize}
The two remedies are thus complementary rather than alternatives: grading is required for any element
degree, and once it is in place, linear elements with one extrapolation step are the cheaper route to
(observed) fourth order.

\begin{remark}
Tensor-product grading refines whole strips rather than corner neighborhoods. Local corner
refinement~\cite{BabuskaKelloggPitkaranta1979} would place the unknowns better but requires unstructured
cross-grid scattering~\cite{OwensEtAl2017,WilsonEatonKophazi2024}; we leave it to future work.
\end{remark}

\subsection{Mean and variance of the detector response}\label{sec:meanvar}
To connect the grading results with the moment computations of \cref{sec:comparison}, we give the
source of \cref{sec:grading} the random part used there, $g=\chi_{D_s}+\tilde g$ with $\tilde g$ centered
and covariance $0.09\,e^{-|x_1-y_1|}e^{-|x_2-y_2|}$ on $D$, and compute the mean and the centered variance of
the total-flux detector response $Q_k$. The mean is computed by a forward sweep and checked against the
adjoint identity (agreement to $4\times10^{-15}$ on every level and grid). The variance on level $l$ is
$\mathbf{z}_{k,l}^\top\mathbf{C}_l\mathbf{z}_{k,l}$, where $\mathbf{z}_{k,l}$ is the coefficient vector of
the discrete adjoint of the detector functional (\cref{sec:moments}) and $\mathbf{C}_l$ the centered
covariance load, assembled exactly. Groups 19--20 are graded with a common $\mu=0.35$; rule~\eqref{eq:mu} would give
$0.350$ and $0.339$. Two references come from Romberg extrapolation of levels 4--6 on two different graded
hierarchies (groups 19--20 graded with $\mu=0.35$, and all groups graded as in \cref{tab:graderr}). They
differ by $1.1\times10^{-8}$ (mean) and $4.2\times10^{-8}$ (variance) relative, about a quarter of the
finest graded errors reported below; this is an empirical check of reference sensitivity, not a bound on
the continuum error. Errors in \cref{tab:meanvar} are against the second reference. To estimate the
propagated error in group~20, we also re-solve group~20 on each of its meshes with all upstream fluxes
taken from the level-6 reference hierarchy, with the same exact cross-grid pairings; by~\eqref{eq:split}
the difference to the ordinary sweep estimates the propagated part of the group-20 contribution
$J_{20}$, up to the error of the level-6 upstream fluxes. With signed errors defined as computed minus
reference, the local and propagated parts in \cref{tab:meanvar} estimate
$-(w_{20}q_k,u^{(20)}-\R_{20}u^{(20)})$ and $-(w_{20}q_k,\theta_{20})$, the detector values of the two terms
in~\eqref{eq:split} with the sign of the error $\varepsilon_{20}=u^{(20)}-u_h^{(20)}$ reversed.

\begin{table}[t]
\centering
\caption{Total-flux detector of \cref{sec:grading} under the random source. Signed relative errors
(computed minus reference) of the mean and of the centered variance, plain and after one Richardson step;
increment ratios $r_l$ of the plain sequences (mean/variance); measured time of forward sweep, adjoint sweep
and contraction on that level; and for the group-20 detector contribution $J_{20}=(w_{20}q_k,u^{(20)})$ the
signed error (total) and its estimated local and propagated parts, total = local + propagated, relative
to $J_{20}$. Parenthesized entries are at the resolution floor of the test.}
\label{tab:meanvar}
\resizebox{\linewidth}{!}{%
\begin{tabular}{rccccccccc}
\toprule
& \multicolumn{2}{c}{mean} & \multicolumn{2}{c}{variance} & & & \multicolumn{3}{c}{group 20}\\
\cmidrule(lr){2-3}\cmidrule(lr){4-5}\cmidrule(lr){8-10}
unknowns & plain & extrap. & plain & extrap. & incr.\ ratios & time & total & local & propagated\\
\midrule
\multicolumn{10}{l}{\emph{all groups uniform}}\\
$9\,409$   & $-5.9\times10^{-5}$ & $-5.3\times10^{-5}$ & $-5.7\times10^{-5}$ & $-6.2\times10^{-5}$ & $-10.8/25.7$ & 1.9\,s & $-2.0\times10^{-4}$ & $(3\times10^{-6})$ & $-2.0\times10^{-4}$\\
$37\,249$  & $-3.0\times10^{-5}$ & $-2.0\times10^{-5}$ & $-3.1\times10^{-5}$ & $-2.3\times10^{-5}$ & $0.62/-0.56$ & 7.9\,s & $-7.5\times10^{-5}$ & $(3\times10^{-6})$ & $-7.9\times10^{-5}$\\
$148\,225$ & $-1.3\times10^{-5}$ & $-7.4\times10^{-6}$ & $-1.4\times10^{-5}$ & $-8.5\times10^{-6}$ & $1.77/1.49$ & 52\,s & $-2.8\times10^{-5}$ & $(3\times10^{-6})$ & $-3.2\times10^{-5}$\\
\multicolumn{10}{l}{\emph{groups 19--20 graded, $\mu=0.35$}}\\
$9\,409$   & $+1.6\times10^{-4}$ & $+1.9\times10^{-6}$ & $+2.3\times10^{-4}$ & $+5.3\times10^{-6}$ & $3.63/3.47$ & 1.8\,s & $+1.8\times10^{-4}$ & $+5.7\times10^{-5}$ & $+1.2\times10^{-4}$\\
$37\,249$  & $+4.0\times10^{-5}$ & $-3.0\times10^{-8}$ & $+5.9\times10^{-5}$ & $-1.7\times10^{-7}$ & $3.95/3.91$ & 8.7\,s & $+4.4\times10^{-5}$ & $+1.4\times10^{-5}$ & $+3.0\times10^{-5}$\\
$148\,225$ & $+9.9\times10^{-6}$ & $-4.1\times10^{-8}$ & $+1.5\times10^{-5}$ & $-1.5\times10^{-7}$ & $4.00/4.00$ & 53\,s & $+1.1\times10^{-5}$ & $+5.6\times10^{-6}$ & $+5.3\times10^{-6}$\\
\bottomrule
\end{tabular}}
\end{table}

\Cref{tab:meanvar} shows that the variance behaves like the mean. On uniform meshes the increments of
both change sign and size irregularly, and extrapolation gains less than a factor of two. With only the
thermal groups graded, both converge with observed ratio 4. Comparing extrapolated values at
$148\,225$ unknowns, the mean error is $4.1\times10^{-8}$ on the graded and $7.4\times10^{-6}$ on the
uniform meshes, and the variance error $1.5\times10^{-7}$ against $8.5\times10^{-6}$. The two finest levels
together, which extrapolation needs, took 62\,s (graded) and 60\,s (uniform) for mean and variance, so
here the comparison is also one at equal measured cost. For group~20 on uniform meshes, the estimated
propagated part dominates the error of $J_{20}$ and decreases with the slow ratio $2.5$--$2.6$ of
group~19, while the local estimate stays at the resolution floor of the test (about $3\times10^{-6}$, set
by the level-6 upstream fluxes) from $9\,409$ unknowns on; for this detector the slow convergence of
group~20 is inherited rather than caused by its own corner singularity. On the graded meshes the total
group-20 error decreases by about a factor of four per refinement; the local and propagated estimates are
of similar size, with different ratios on the finest pair (2.5 and 5.6), and the local part is larger than
on uniform meshes, presumably because grading coarsens the cells near the detector.

\section{Three ways to compute second moments}\label{sec:moments}

\subsection{Sparse tensor approximation}
For nested multigroup spaces $\mathcal{V}_0\subset\mathcal{V}_1\subset\cdots$, the combination technique
writes the sparse tensor approximation of $\mathcal{U}$ as a signed sum of full tensor approximations on
the mixed-level tensor spaces $\mathcal{V}_{l_1}\otimes\mathcal{V}_{l_2}$ with $l_1+l_2\in\{L+L_0-1,L+L_0\}$, $l_i\ge
L_0$~\cite{HarbrechtPetersSiebenmorgen2013,GriebelSchneiderZenger1992}. Each component equals
$(\mathcal{S}_{l_1}\otimes\mathcal{S}_{l_2})\mathcal{F}$, with $\mathcal{S}_l$ the multigroup sweep on
level $l$, and is computed by two sweeps with many right-hand sides, as in~\cite[Eq.~(61)]{FJM19}.
For the covariance, we use the same combination formula with $\mathcal{C}_f$ in place of $\mathcal{F}$.
The sweeps, which dominate the cost (\cref{sec:meshscale}), do not depend on the number $K$ of
outputs; extracting the outputs does, from the $K$ diagonal entries of the output covariance for a
variance map to $K^2$ entries for a full matrix. The combination
technique relies on mixed regularity of the second moment, which is inherited from the source
covariance~\cite{vonPetersdorffSchwab2006}; this matters below. Group-dependent levels
$l+\delta_e$ fit into this framework without additional components, giving each group pair its own
sparse index set; in a one-dimensional prototype this saved a factor of 2--5.5 at equal accuracy, and
two-dimensional results are reported in \cref{sec:meshscale}.

\Cref{sec:grading} extrapolates a detector response as the spatial meshes are refined. We also
extrapolate a second-moment output $J$ in the combination index $n=L+L_0$, from its combination values
$J_n$. With two tensor factors, the number of contributions on a combination layer grows linearly with
its index, which motivates the model $J_n=J+4^{-n}(\alpha+\beta n)$~\cite{BungartzGriebelRude1994}. The
three-level estimate
\begin{equation}\label{eq:combextrap}
\tilde J_n=\tfrac19\big(16J_n-8J_{n-1}+J_{n-2}\big)
\end{equation}
cancels both terms in this model. In the one-dimensional multigroup prototype, it reduced the error for
the groups 18--20 detector from $3.3\times10^{-5}$ to $2.2\times10^{-8}$ at $n=8$ (Supplementary
Material, Table~S1).

Details of both one-dimensional experiments are given in the Supplementary Material (Section~S1);
group-dependent levels in two dimensions are treated in \cref{sec:meshscale}.

\subsection{Adjoint representation}
For linear outputs, $Q_k=(\mathbf{q}_k,\mathcal{S}\mathbf{f})=(\mathcal{S}^*\mathbf{q}_k,\mathbf{f})$, so that
\begin{equation}\label{eq:adjoint}
\E[Q_kQ_{k'}]=\big\langle \boldsymbol{\zeta}_k\otimes\boldsymbol{\zeta}_{k'},\mathcal{F}\big\rangle,\qquad
\boldsymbol{\zeta}_k=\mathcal{S}^*\mathbf{q}_k,
\end{equation}
and the covariance of $Q_k$ and $Q_{k'}$ is obtained with $\mathcal{C}_f$ in place of $\mathcal{F}$,
where $\mathcal{S}^*$ is the adjoint (importance) multigroup operator~\cite{Lewins1965}, solved by
a backward sweep from the thermal to the fast groups, with the transposed cross-grid scattering
matrices. At the discrete level the identity is exact: with $\mathbf{z}_{k,l}$ the coefficient vector of the
discrete adjoint on level $l$ and $\mathbf{F}_l$, $\mathbf{C}_l$ the raw and centered moment loads,
$\mathbf{z}_{k,l}^\top\mathbf{F}_l\mathbf{z}_{k',l}$ reproduces the full tensor Galerkin second moment on
$\mathcal{V}_l\otimes\mathcal{V}_l$ evaluated on the outputs, including group-dependent grids, and
$\mathbf{z}_{k,l}^\top\mathbf{C}_l\mathbf{z}_{k,l}$ the variance. This makes it a verification
tool as well as a method: we checked every mixed-level component of the combination technique and every
detector mean against it, to $10^{-15}$. The cost is one adjoint sweep per output, with factorizations
shared across outputs, plus the contraction with the covariance load. A full $K\times K$ matrix needs
all pairwise contractions, a $K$-entry variance map only the diagonal ones.

\subsection{Multilevel Monte Carlo}
Sampling $g$ and solving one forward sweep per sample, the raw second moment $\E[\mathbf{Q}\mathbf{Q}^\top]$
is estimated by sample averages; MLMC combines such estimators on levels $1,\dots,L$
\cite{Giles2015,BarthSchwabZollinger2011}. With $\mathbf{Q}_l$ the output vector computed on level $l$, the
level-$l$ estimator averages the coupled difference $\Delta_l=\mathbf{Q}_l\mathbf{Q}_l^\top-
\mathbf{Q}_{l-1}\mathbf{Q}_{l-1}^\top$ over $M_l$ samples, with $\Delta_1=\mathbf{Q}_1\mathbf{Q}_1^\top$ on the
first level, and $\mathbf{Q}_l$, $\mathbf{Q}_{l-1}$ computed from the \emph{same} realization of $g$: the
Gaussian field is drawn jointly at the quadrature points of both grids (Cholesky factors of the
one-dimensional kernel matrices). The covariance of the centered sampled load agrees with the
deterministic covariance load assembled at the same quadrature points. For a target relative RMS sampling
error $\varepsilon$ the sample sizes follow the standard law
$M_l=\big\lceil\varepsilon_a^{-2}\sqrt{v_l/t_l}\sum_m\sqrt{v_mt_m}\big\rceil$, with
$\varepsilon_a=\varepsilon\|\E[\mathbf{Q}\mathbf{Q}^\top]\|_F$, where the norm is the pilot estimate on the
finest level, pilot variances $v_l=\E[\|\Delta_l-\E[\Delta_l]\|_F^2]$ estimated from 200 pilot samples per
level (100 on level 4), and costs $t_l$ per sample; the bias
of the finest level is not included. As for the sparse tensor, the sweeps do not depend on $K$, whereas
accumulating $\mathbf{Q}_l\mathbf{Q}_l^\top$ costs $O(K^2)$ per sample for a full matrix; the method makes no
use of linearity in the random input.

\section{Numerical comparison of second-moment methods}\label{sec:comparison}

\subsection{Setup}
We use the configuration on the right of \cref{fig:geometry}, with a 2\,cm coarse mesh, all 20
groups and $\mathbb{Q}_1$ elements. The source is $f^{(e)}=s_e\,g$ in groups 1--4 with
$g=\chi_{D_s}+\tilde g$, where $\tilde g$ is a centered field on all of $D$ with separable
exponential covariance $0.09\,e^{-|x_1-y_1|}e^{-|x_2-y_2|}$. This high-rank covariance provides a test of
the tensor approximation. The outputs are box averages of the thermal flux
$u^{(19)}+u^{(20)}$ over $K=36$, $144$, $576$ or $2304$ boxes of side 2, 1, 0.5 or 0.25\,cm, and we
compute the raw $K\times K$ second-moment matrix $\E[\mathbf{Q}\mathbf{Q}^\top]$. Errors are relative in the Frobenius norm, against
the adjoint representation on graded meshes at level 5 ($37\,249$ unknowns per group). All
computations used the same solver, assembly and data layout (see the Data availability statement), so
the timings compare the algorithms on equal terms; absolute times would change with an optimized
implementation, and the factors reported below should be read as indicative to within a factor of about
two.

\subsection{Results}

\begin{table}[t]
\centering
\caption{Relative error of the second-moment matrix and wall-clock time, uniform meshes.
The sparse tensor computes all $K$ in one run.}
\label{tab:compare}
\resizebox{\linewidth}{!}{%
\begin{tabular}{lcccc}
\toprule
method & $K=36$ & $K=144$ & $K=576$ & $K=2304$\\
\midrule
adjoint, level 3 & $3.1\times10^{-3}$ (0.6\,s) & $3.4\times10^{-3}$ (1.0\,s) & $3.6\times10^{-3}$ (4.5\,s) & $3.7\times10^{-3}$ (18\,s)\\
adjoint, level 4 & $9.5\times10^{-4}$ (2.7\,s) & $1.1\times10^{-3}$ (5.1\,s) & $1.2\times10^{-3}$ (21\,s) & $1.2\times10^{-3}$ (87\,s)\\
sparse, $L=3$, $L_0=2$ (30\,s) & $8.7\times10^{-3}$ & $8.6\times10^{-3}$ & $8.6\times10^{-3}$ & $8.7\times10^{-3}$\\
sparse, $L=4$, $L_0=1$ (72\,s) & $7.0\times10^{-3}$ & $6.9\times10^{-3}$ & $6.9\times10^{-3}$ & $6.9\times10^{-3}$\\
sparse, $L=4$, $L_0=2$ (187\,s) & $1.3\times10^{-3}$ & $1.5\times10^{-3}$ & $1.5\times10^{-3}$ & $1.6\times10^{-3}$\\
\bottomrule
\end{tabular}}
\end{table}

\begin{table}[t]
\centering
\caption{Pilot statistics for Monte Carlo on graded meshes, $K=144$: time per sample (batched) and
standard deviation of a single-level sample $\mathbf{Q}_l\mathbf{Q}_l^\top$ and of the level difference
$\Delta_l$, both relative to the finest-level pilot estimate of $\|\E[\mathbf{Q}\mathbf{Q}^\top]\|_F$. These
are the inputs of the sample allocation in \cref{sec:moments}.}
\label{tab:mc}
\begin{tabular}{lcccc}
\toprule
level & 1 & 2 & 3 & 4\\
\midrule
time per sample & 1.0\,ms & 2.1\,ms & 9.1\,ms & 46.9\,ms\\
rel.\ std, single level & 1.25 & 1.64 & 1.15 & 1.52\\
rel.\ std, level difference & 1.251 & 0.374 & 0.194 & 0.111\\
\bottomrule
\end{tabular}
\end{table}

\begin{figure}[t]
\centering
\includegraphics[width=0.75\linewidth]{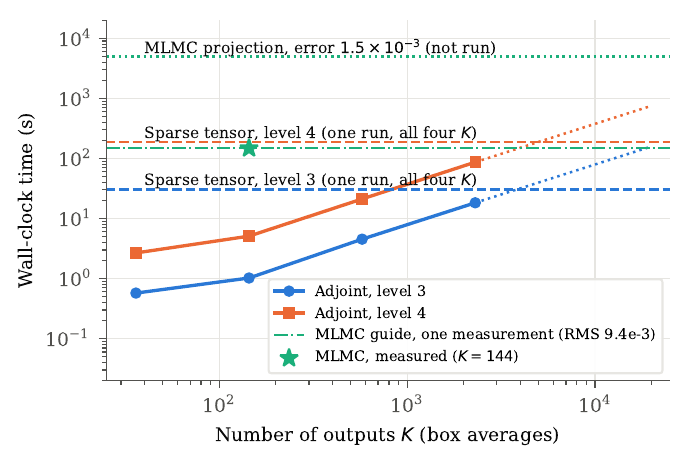}
\caption{Wall-clock time for the full $K\times K$ matrix against the number of outputs $K$, measured
for $K\le2304$. The adjoint timings grow approximately linearly in $K$ over the tested range (dotted:
extrapolation). The sparse tensor computes the
matrices for all four $K$ in one run, whose time is dominated by the $K$-independent sweeps. MLMC: measured mean of four
runs at $K=144$ and $\varepsilon=8.7\times10^{-3}$ (marker; the dash-dotted line is a guide based on this
single measurement), and a projection to $1.5\times10^{-3}$ with the measured $\varepsilon^{-2}$ constant
(dotted, not run). Errors:
adjoint $3.1$--$3.7\times10^{-3}$ (level 3) and $0.95$--$1.2\times10^{-3}$ (level 4); sparse tensor
$8.7\times10^{-3}$ (level 3) and $1.3$--$1.6\times10^{-3}$ (level 4).}
\label{fig:cost}
\end{figure}

\Cref{tab:compare,tab:mc} and \cref{fig:cost} lead to the following observations.
\begin{itemize}
\item \emph{The sparse tensor needs a sufficiently fine minimal level.} At $L=4$, increasing $L_0$ from 1
(1\,cm cells) to 2 reduces its error from about $7\times10^{-3}$ to $1.3$--$1.6\times10^{-3}$
(\cref{tab:compare}): the coarsest level must represent the thermal layers, whose diffusion lengths are
0.05--0.2\,cm. This is the minimal-resolution requirement noted
in~\cite{FJM19}.
\item \emph{The adjoint method is the fastest option over the tested range, $K\le2304$.} At level 4
it costs about $0.04$\,s per output and is slightly more accurate than the sparse tensor.
\item \emph{MLMC took about five times as long as the sparse tensor at the tested RMS error.}
\emph{Measured:} we ran MLMC on levels 1--4 for $K=144$ with
target relative RMS error $\varepsilon=8.7\times10^{-3}$, the accuracy of the level-3 sparse tensor,
with $52\,143$, $10\,607$, $2\,671$ and $674$ samples per level from the law of
\cref{sec:moments} and the pilot variances of \cref{tab:mc}. In four independent runs the errors
against the level-5 reference were $2.7$, $7.5$, $14.0$ and $9.5\times10^{-3}$ (RMS
$9.4\times10^{-3}$, of which the level-4 bias accounts for $9.6\times10^{-4}$), and each run took
2.4--2.5 minutes including set-up, against 30\,s for the sparse tensor at level 3 and 1.0\,s for the
adjoint method at level 3, which is more accurate ($3.4\times10^{-3}$). \emph{Projected:} with the
measured constant $11.2\,\mathrm{ms}/\varepsilon^2$ (the allocation predicted 2.2 minutes of sampling at
$8.7\times10^{-3}$), a sampling error of $1.5\times10^{-3}$ would take about 1.4 hours, against 187\,s
for the sparse tensor and 5\,s for the adjoint method at level 4; this run was not performed. For this
fixed four-level hierarchy, the projected sampling work scales as $\varepsilon^{-2}$, where $\varepsilon$ is
the relative RMS sampling-error tolerance. This projection excludes the finest-level discretization bias.
\item \emph{Grading does not help for these outputs.} On graded meshes the errors are similar or
slightly larger (sparse, $L=4$, $L_0=2$: $2.5$--$2.7\times10^{-3}$; adjoint, level 4:
$0.8$--$1.1\times10^{-3}$). Box averages in the bulk are insensitive to the corner singularities,
in contrast to the detector responses of \cref{sec:grading}.
\end{itemize}

\subsection{Variance maps at mesh scale}\label{sec:meshscale}
We now take boxes of side $1/16$\,cm, i.e.\ $K=36\,864$ outputs, about one per node at level 5, and
compute only the variance map (covariance part, $K$ entries) of the box-averaged thermal flux, not the
$K\times K$ matrix of \cref{tab:compare}. The sparse tensor
($L_0=2$) computes the whole map. We estimate the full-map adjoint time by scaling the timing for 512
randomly chosen boxes. All errors are measured on these 512 boxes against the adjoint method at level 6
($148\,225$ unknowns per group). To fit in memory, the sweeps are applied to blocks of right-hand sides,
and factorizations are recomputed per block on level 5; this cost is charged to the sparse tensor.

\begin{table}[t]
\centering
\caption{Mesh-scale variance maps ($K=36\,864$ entries, not the $K\times K$ matrix), separable
covariances: relative error on 512 sampled boxes and wall-clock time for the whole map. Adjoint times
are extrapolated linearly from 512 boxes; sparse tensor times are measured.}
\label{tab:meshscale}
\resizebox{\linewidth}{!}{%
\begin{tabular}{lcccccc}
\toprule
& \multicolumn{2}{c}{exponential} & \multicolumn{2}{c}{Mat\'ern-$3/2$} & \multicolumn{2}{c}{Gaussian}\\
method & error & time & error & time & error & time\\
\midrule
adjoint, level 4 & $8.5\times10^{-4}$ & 19\,min & $1.1\times10^{-3}$ & 19\,min & $1.1\times10^{-3}$ & 18\,min\\
adjoint, level 5 & $2.3\times10^{-4}$ & 91\,min & $2.7\times10^{-4}$ & 104\,min & $2.7\times10^{-4}$ & 86\,min\\
sparse, $L=4$, $L_0=2$ & $2.0\times10^{-3}$ & 2.1\,min & $1.1\times10^{-3}$ & 2.3\,min & $1.1\times10^{-3}$ & 1.9\,min\\
sparse, $L=5$, $L_0=2$ & $2.2\times10^{-3}$ & 11\,min & $3.0\times10^{-4}$ & 13\,min & $3.0\times10^{-4}$ & 11\,min\\
\bottomrule
\end{tabular}}
\end{table}

\Cref{tab:meshscale} contains the main result of this section. We use three separable covariances
$0.09\,k(x_1-y_1)k(x_2-y_2)$ of increasing smoothness: exponential, $k(d)=e^{-|d|}$; Mat\'ern-$3/2$,
$k(d)=(1+\sqrt3|d|)e^{-\sqrt3|d|}$; and Gaussian, $k(d)=e^{-d^2}$. For the two smooth kernels the
sparse tensor reaches the accuracy of the full tensor at the same level at a fraction of the cost:
1.9--2.3 against 18--19 minutes at level 4 and 11--13 against 86--104 minutes at level 5, i.e.\
7--10 times faster than the adjoint baseline with Kronecker contraction, whose times are extrapolated
from 512 boxes. For the exponential covariance its error did not decrease from level 4 to
level 5 ($2.0$ and $2.2\times10^{-3}$).
The gap between sparse and full tensor at the same level is $8.3\times10^{-3}$ and $2.3\times10^{-3}$
at levels 3 and 4 for the exponential kernel, against $4.3\times10^{-4}$ and $8.0\times10^{-5}$ for
Mat\'ern-$3/2$ and $4.2\times10^{-4}$ and $8.1\times10^{-5}$ for the Gaussian kernel. We verified that this is not an implementation artefact: every mixed-level component
agrees to $10^{-15}$ with an independent adjoint evaluation, raising the minimal level to $L_0=3$ does not
help, and the error is not concentrated near material interfaces (4--5\% of the squared error within
$0.25$\,cm of an interface, which holds 17\% of the boxes). We relate the difference to the kink of the exponential
kernel along $x_1=y_1$ and $x_2=y_2$: the mixed derivative of $e^{-|x_1-y_1|}$ with respect to $x_1$ and
$y_1$ contains a Dirac mass on the diagonal, which makes the mixed-regularity assumptions of the
combination technique harder to meet, and the effect is most visible when the diagonal is evaluated at
mesh scale. The Mat\'ern-$3/2$ kernel, whose one-dimensional profile is $C^2$ but not
$C^3$ at the origin, already behaves like the Gaussian kernel over the tested levels. In these runs the relative errors for the two smooth kernels
coincide to the digits shown, although their variance maps differ by 63\%.

The sparse tensor estimates of~\cite{vonPetersdorffSchwab2006} assume mixed regularity of the
second moment of the order of the element degree in each pair of variables. The one-dimensional factor
$e^{-|t|}$ lies only in $H^{3/2-\varepsilon}$, so for the exponential kernel these assumptions are harder to
meet; this does not by itself establish a reduced rate for the solution covariance evaluated on
shrinking boxes. Over the tested levels the separable gap decreases from $8.3\times10^{-3}$ to
$2.3\times10^{-3}$ between levels 3 and 4, and the isotropic one (below) is $6.0$ and $6.6\times10^{-4}$ at
levels 4 and 5. These data do not determine an asymptotic
rate, nor whether the gap levels off, and we draw no conclusion about box averages of other sizes; a
sparse run at level 6 against a level-7 reference (about 32\,GB of memory) would be needed.

\paragraph{Group-dependent levels}
We placed each group on level $l+\delta_e$, with one shift for the source groups 1--4, one for the
fast groups 5--18 and one for the thermal groups 19--20, keeping the cross-grid scattering exact; the
adjoint and forward evaluations again agree to $10^{-15}$. Screening ten shift patterns with the adjoint
method on the 512 sampled boxes (Gaussian kernel) shows that the thermal groups carry the error:
refining only groups 19--20 by one level lowers the level-4 error from $1.07\times10^{-3}$ to
$3.7\times10^{-4}$, comparable to uniform level 5 ($2.7\times10^{-4}$), in 29\,s instead of 80\,s, i.e.\ at
36\% of the time. Coarsening the fast groups alone loses accuracy ($1.3\times10^{-3}$), and combined
with the thermal refinement it gives $6.9\times10^{-4}$ at the cost of uniform level 4. For the sparse
tensor the same shift gives accuracy comparable to uniform level 5 ($3.8\times10^{-4}$ against
$3.0\times10^{-4}$ on the full map) in 7.3 instead of 11.4 minutes. The gain is smaller than for the
adjoint method because in the two-step evaluation the second sweep has one right-hand side per
unknown of the first sweep's output grid, so refining the output groups multiplies its cost by four.
The level-6 reference differs from its extrapolation with level 5 by $1.2\times10^{-4}$; against the
extrapolated reference the errors above are 1.3--1.5 times larger, and the comparisons are unchanged.

\paragraph{Non-separable covariances}
For a separable source covariance, the load has Kronecker structure. We therefore repeated the
mesh-scale experiment with the isotropic covariances $0.09\,k(|x-y|)$, $k(r)=e^{-r}$ and
$k(r)=(1+\sqrt3r)e^{-\sqrt3r}$ (Mat\'ern-$3/2$). On each component the covariance is replaced by its
$\mathbb{Q}_1\otimes\mathbb{Q}_1$ nodal interpolant, so that the centered covariance load between levels
$l_1$ and $l_2$ is $\mathbf{M}_{l_1}\boldsymbol{\Sigma}(X_{l_1},X_{l_2})\mathbf{M}_{l_2}^\top$, with mass matrices
$\mathbf{M}_l$ and the kernel matrix $\boldsymbol{\Sigma}$ evaluated at the grid nodes $X_l$. As an empirical consistency check, for the separable exponential the
variances on the 512 sampled boxes obtained with this representation differ from those with exact
quadrature by $8.3\times10^{-3}$ and $2.1\times10^{-3}$ (relative, Euclidean norm over the boxes) at levels
3 and 4, a ratio of 4; all
errors are measured against the level-6 adjoint solution with the same kernel representation, which
both methods share. The adjoint contraction $\mathbf{z}_{k,l}^\top\mathbf{C}_l\mathbf{z}_{k,l}$ was first
evaluated in row blocks of $\boldsymbol{\Sigma}$ (never stored), which roughly doubles the cost of the adjoint method. On the uniform grid, however, the
nodal kernel matrix is block Toeplitz, and a circulant embedding~\cite{GrahamEtAl2018} applies it by
FFT; this agrees with the
dense contraction to $6\times10^{-15}$ and makes the contraction a small part of the cost. With it we
timed the adjoint method directly: the full level-4 map ($K=36\,864$) took 19.0 minutes (1\,041\,s of
adjoint solves, 97\,s of FFT contraction, about 1\,s of set-up and output extraction), and $4\,608$ boxes
at level 5 took 12.6 minutes (686\,s solves, 64\,s contraction), i.e.\ about 101 minutes for the full
map by linear extrapolation. The sparse tensor spends almost all its time in the two sweeps per
component (level 5: 318\,s and 324\,s, covariance load 4\,s, extraction of the $K$ diagonal entries
7\,s). Repeated sparse runs differed by up to 30\% in wall-clock time on our shared machine, so we give
ranges. \Cref{tab:nonsep} shows that the accuracy picture of \cref{tab:meshscale} carries over. For the
Mat\'ern-$3/2$ kernel the sparse tensor reaches the accuracy of the full tensor at the same level, with a
gap of $9.1\times10^{-5}$ and $5.2\times10^{-5}$ at levels 4 and 5, and is 7.6--10.5 times faster than the
FFT-based adjoint method at level 4 (both timed on the full map) and 7.3--9.2 times faster at level 5
(adjoint time extrapolated from $4\,608$ boxes); against the dense contraction the factors would be
10--17. For the isotropic exponential kernel the sparse error does decrease, from $1.7\times10^{-3}$ to
$9.2\times10^{-4}$ between levels 4 and 5, but its gap to the full tensor barely changes ($6.0$ and
$6.6\times10^{-4}$); for the separable exponential the map error itself barely changes ($2.0$ and
$2.2\times10^{-3}$). For both separable and isotropic kernels, the sparse and full tensor approximations
agreed more closely for Mat\'ern-$3/2$ than for the exponential kernel over the levels tested.
Hierarchical matrix methods offer another approach to second-moment computation for elliptic problems
with rough random loads~\cite{DolzHarbrechtPeters2017}.

\begin{table}[t]
\centering
\caption{Mesh-scale variance maps ($K=36\,864$ entries) with isotropic covariances: relative error on 512
sampled boxes against the level-6 adjoint solution, and wall-clock time for the full map. Times are
kernel-independent; m = measured on the full map, e = extrapolated linearly from the number of boxes
given; ranges are repeated runs.}
\label{tab:nonsep}
\resizebox{\linewidth}{!}{%
\begin{tabular}{lccl}
\toprule
method & error, exponential & error, Mat\'ern-$3/2$ & time\\
\midrule
adjoint, level 4, dense contraction & $1.2\times10^{-3}$ & $1.3\times10^{-3}$ & 25\,min (e, 512)\\
adjoint, level 4, FFT contraction & $1.2\times10^{-3}$ & $1.3\times10^{-3}$ & 19.0\,min (m)\\
adjoint, level 5, dense contraction & $3.0\times10^{-4}$ & $3.1\times10^{-4}$ & 180--189\,min (e, 512)\\
adjoint, level 5, FFT contraction & $3.0\times10^{-4}$ & $3.1\times10^{-4}$ & 101\,min (e, $4\,608$)\\
sparse, $L=4$, $L_0=2$ & $1.7\times10^{-3}$ & $1.3\times10^{-3}$ & 1.8--2.5\,min (m)\\
sparse, $L=5$, $L_0=2$ & $9.2\times10^{-4}$ & $3.5\times10^{-4}$ & 10.9--13.8\,min (m)\\
\bottomrule
\end{tabular}}
\end{table}

\section{Conclusions}\label{sec:conclusions}

For down-scattering multigroup diffusion on conforming group-dependent spaces with exact scattering
pairings, the propagated error of each group is bounded in $L^2$ by scattering-to-removal ratios times
the upstream errors, and the total errors satisfy $E\le(I-G)^{-1}\eta$. For linear outputs, the error
splits exactly into local terms and a coupling term bounded by products of primal and adjoint errors;
under the assumptions of \cref{cor:rates} with $k=1$, the coupling contributes only $O(h^4)$ after one
Richardson step. In a smooth test, most of the group-to-group shift came from the local errors.

In a heterogeneous shielding problem, corner singularities in the thermal groups limited the detector
accuracy, and on uniform meshes the group-20 error was almost entirely propagated. Grading only the
thermal groups made the convergence regular: after one Richardson step, the error was 85 times smaller
than on uniform meshes at equal degrees of freedom ($\mu=0.5$), and with $\mu=0.35$ the extrapolated mean
and variance were about 180 and 57 times more accurate at comparable measured cost. With grading in all
groups, the finest extrapolated increments were consistent with fourth-order behavior. Quadratic elements
converged at the same corner-limited rate on uniform meshes.

With the exact discrete adjoint identity as reference, the adjoint method was fastest for full
second-moment matrices ($K\le2304$), and MLMC at about $10^{-2}$ RMS error took five times as long as the
sparse tensor. For the full level-4 variance map with an isotropic Mat\'ern-$3/2$ covariance, with both
methods timed on the whole map, the sparse tensor was 7.6--10.5 times faster than the FFT-based adjoint at
comparable error; at level 5 the adjoint time was projected from $4\,608$ boxes. Map errors were measured
on 512 sampled boxes against the level-6 adjoint solution, with the shared nodal kernel representation
for the isotropic kernels. For the exponential kernels tested, the full-tensor approximation was more
accurate at the finest level. Separately from the mesh extrapolation of
\cref{sec:grading}, extrapolation in the combination index reduced a second-moment detector error by
three orders of magnitude in a one-dimensional prototype. Random cross sections, for which sampling
methods become natural, are the next step.

\section*{Acknowledgements}
This work was partially funded by ANID Fondecyt Regular 1231112.

\section*{Data availability}
The code and run records supporting the numerical results are publicly available at
\url{https://github.com/cfjerez-sci/multigroup-diffusion-uq} (commit \texttt{1e3917f}) under the MIT
License. All computations used Python 3.13 with NumPy 2.5.3 and SciPy 1.18.1 (OpenBLAS 0.3.34 with
default threading) on a 2-core Linux machine with 7\,GB of memory; sparse systems were factorized by
SuperLU (\texttt{scipy.sparse.linalg.splu}/\texttt{spsolve}, default COLAMD ordering; minimum-degree
ordering on $A^\top+A$ for the level-7 references of Supplementary Section~S3). For
\cref{tab:nonsep}, adjoint sweeps processed 384 right-hand sides at a time (96 on level 6), boxes were
treated in blocks of $4\,096$ and the FFT contraction in blocks of 256 columns; the sparse tensor applied
its sweeps to blocks of at most $6\times10^6$ matrix entries, and factorizations were cached for grids
below $2\times10^4$ (sparse tensor) or $6\times10^4$ (adjoint) unknowns.

\section*{Declaration of generative AI and AI-assisted technologies in the manuscript preparation process}
During preparation of this work, I used the AI tools Claude (Anthropic) and ChatGPT (OpenAI) to assist with implementing and running the numerical
experiments, checking derivations, and drafting and revising the text. I reviewed and verified all code,
results and text, and take full responsibility for the content.

\end{document}